\documentclass[11pt,a4paper]{amsart}
\usepackage[utf8]{inputenc}
\usepackage[T1]{fontenc}
\usepackage{amsmath,amssymb,amsthm}

\newtheorem{theorem}{Theorem}[section]
\newtheorem{proposition}[theorem]{Proposition}
\newtheorem{lemma}[theorem]{Lemma}
\newtheorem{corollary}[theorem]{Corollary}
\theoremstyle{definition}

\theoremstyle{remark}
\newtheorem{remark}[theorem]{Remark}

\title[Module Structure and Landweber Exactness of $\Lambda_B$]{The Coefficient Ring of the Universal Buchstaber Formal Group Law: Module Structure and Landweber Exactness}

\author{Malkhaz Bakuradze}
\address{Department of Algebra and Geometry, Faculty of Exact and Natural Sciences, Ivane Javakhishvili Tbilisi State University, and A. Razmadze Mathematical Institute, Tbilisi, Georgia}
\email{malkhaz.bakuradze@tsu.ge}

\makeatletter
\@namedef{subjclassname@2020}{\textup{2020} Mathematics Subject Classification}
\makeatother
\subjclass[2020]{55N22; 55N34}

\keywords{Complex cobordism, $c_1$-spherical cobordism, universal Buchstaber formal group law, Landweber exactness, elliptic cohomology}

\begin{document}
	
	\begin{abstract}
		Let $\Lambda_B$ be the classifying ring of the universal Buchstaber formal group law $F_B$, and let $\overline{\Lambda}_B := \Lambda_B / \Lambda_B^{\mathrm{tors}}$ be its torsion-free quotient modulo the $2$-torsion ideal. Using the formulas of Buchstaber--Bunkova and Buchstaber--Ustinov, we show that $F_B$ is strictly isomorphic over $\overline{\Lambda}_B$ itself (without inverting $2$) to the formal group law of an integral Weierstrass elliptic curve $E_W$ with discriminant $\Delta_W \in \overline{\Lambda}_B^{-24}$. Our main structural result establishes freeness of $\overline{\Lambda}_B$ over polynomial subrings at every prime: $\overline{\Lambda}_B \otimes \mathbb{Z}_{(2)}$ is a free $\mathbb{Z}_{(2)}[\alpha_1, \beta_2, \alpha_3]$-module, while for every odd prime $p \ge 3$, $\overline{\Lambda}_B \otimes \mathbb{Z}_{(p)}$ is a free $\mathbb{Z}_{(p)}[a, d, b]$-module, implying globally that $\overline{\Lambda}_B[1/2]$ is a free $\mathbb{Z}[1/2][a, d, b]$-module. As a consequence, $F_B$ is Landweber exact integrally over $\overline{\Lambda}_B[\Delta_W^{-1}]$ at all primes $p \ge 2$. After inverting $2$, this yields a natural isomorphism of multiplicative cohomology theories $MU^*(-) \otimes_{MU^*} \Lambda_B[1/2, \Delta^{-1}] \xrightarrow{\sim} MU^*_{\Sigma}(-)[1/2, \Delta^{-1}]$ on finite CW complexes, together with an explicit additive splitting into shifted copies of the elliptic theory over $\mathbb{Z}[1/2][a, d, b, \Delta^{-1}]$.
	\end{abstract}
	
	\maketitle
	
	\section{Introduction and the Integral Weierstrass Model}
	
	We use cohomological grading throughout, so that $MU^{-2n} = MU_{2n}$ and $|x| = 2$ for the canonical complex orientation class $x \in MU^2(\mathbb{C}P^\infty)$. Following \cite{Buchstaber1990,Bakuradze2014,Bakuradze2022}, let $F_B(x,y)$ be the universal Buchstaber formal group law over its classifying ring $\Lambda_B$, given by
	\[
	F_B(x,y) = \frac{x^2 A(y) - y^2 A(x)}{x B(y) - y B(x)}.
	\]
	In the notation of \cite[\S 2.3, (2.13)]{BuchstaberUstinov2015}, $\Lambda_B$ is the ring $\mathcal{R}_5$ with
	\[
	A(x) = 1 + \alpha_1 x + \sum_{n \ge 3} \alpha_n x^n, \qquad
	B(x) = 1 + \sum_{n \ge 2} \beta_n x^n, \qquad \alpha_2 = \beta_1 = 0.
	\]
	Let $\overline{\Lambda}_B := \Lambda_B / \Lambda_B^{\mathrm{tors}}$ denote the torsion-free quotient of $\Lambda_B$. We begin by recalling the structural results of Buchstaber and Ustinov \cite{BuchstaberUstinov2015} that will be used throughout.
	
	\begin{theorem}[{\cite[Theorem~6.1 and Lemma~6.2]{BuchstaberUstinov2015}}]\label{thm:BU}
		\begin{enumerate}
			\item All torsion in $\Lambda_B$ has order $2$, and the torsion-free quotient $\overline{\Lambda}_B$ embeds into the polynomial ring $\overline{\Lambda}_B \otimes \mathbb{Q} \cong \mathbb{Q}[\alpha_1, \beta_2, \alpha_3, \beta_4]$. In particular, $\overline{\Lambda}_B$ is an integral domain with graded ranks
			\[
			\operatorname{rank}_{\mathbb{Z}}\bigl(\overline{\Lambda}_B^{-2m}\bigr)
			= \bigl[t^m\bigr]\frac{1}{(1-t)(1-t^2)(1-t^3)(1-t^4)}.
			\]
			For every prime $p \ge 2$, the localization $\overline{\Lambda}_B \otimes \mathbb{Z}_{(p)}$ is multiplicatively generated by $\alpha_1, \beta_2, \alpha_3, \beta_4$ and $\beta_{p^r}$ ($r \ge 1$).
			\item For every prime $p \ge 2$ and every $r \ge 1$ ($r \ge 2$ when $p = 2$), the generators $\beta_{p^r}$ satisfy a homogeneous relation in $\overline{\Lambda}_B$ of the form
			\begin{equation}\label{eq:BU-rel}
				\gamma_2(r)\,\beta_{p^r}^p
				= \gamma_1(r)\,p\beta_{p^{r+1}}
				+ P_{p,r}(\alpha_1, \beta_2, \alpha_3, \beta_4, \beta_p, \dots, \beta_{p^r}),
			\end{equation}
			where $\gamma_1(r), \gamma_2(r) \in \mathbb{Z}$, $\gcd(\gamma_2(r), p) = 1$, and $\deg_{\beta_{p^r}}(P_{p,r}) < p$.
		\end{enumerate}
	\end{theorem}
	
	\begin{remark}
		In \cite[Lemma~6.2]{BuchstaberUstinov2015}, the relation \eqref{eq:BU-rel} is deduced by passing modulo $p^2$ and the ideal $J$ generated by elements of degree strictly less than $p^r$: one shows that $A(x) \equiv B(x)^2 \pmod{J, p^2}$, which reduces $F_B$ modulo $(J, p^2)$ to the universal Abel formal group law $F_{Ab}$, where the corresponding relation holds by \cite[Lemma~5.4]{BuchstaberUstinov2015}. Notice that when $p = 3$ and $r = 1$, we have $\beta_3 = 2\alpha_3$, so $\beta_3$ is already among the rational generators; we treat this case explicitly in Section~2.
	\end{remark}
	
	We now attach an \emph{integral} Weierstrass elliptic curve to $F_B$ over $\overline{\Lambda}_B$. The normalized invariant differential of $F_B$ is $dx/w(x)$, where
	\[
	w(x) := \frac{\partial F_B}{\partial y}(x,0) = B(x) + \alpha_1 x = 1 + \alpha_1 x + \sum_{n \ge 2} \beta_n x^n.
	\]
	By \cite[(6.14)]{BuchstaberUstinov2015}, over $\overline{\Lambda}_B$ one has the identity
	\[
	2A(x) = 2B(x)^2 + 2\alpha_1 x B(x) - 2\beta_2 x^2 - x B'(x)(B(x) + \alpha_1 x),
	\]
	and in particular $\beta_3 = 2\alpha_3$. Define the elements of $\overline{\Lambda}_B$:
	\begin{align*}
		a &:= \alpha_1^2 + 8\beta_2 \in \overline{\Lambda}_B^{-4}, \\
		d &:= 3\alpha_3 + \alpha_1\beta_2 \in \overline{\Lambda}_B^{-6}, \\
		b &:= 8\beta_4 + 4\beta_2^2 + 2\alpha_1^2\beta_2 + 18\alpha_1\alpha_3 \in \overline{\Lambda}_B^{-8}, \\
		c &:= d^2 \in \overline{\Lambda}_B^{-12}.
	\end{align*}
	Over $\overline{\Lambda}_B[1/2]$, these relations yield
	\begin{equation}\label{eq:alpha-beta}
		\begin{aligned}
			\beta_2 &= \frac{a - \alpha_1^2}{8}, \qquad
			24\alpha_3 = 8d - a\alpha_1 + \alpha_1^3, \\
			\beta_4 &= -\frac{96 d\alpha_1 + a^2 - 10 a\alpha_1^2 - 16b + 9\alpha_1^4}{128},
		\end{aligned}
	\end{equation}
	where the middle identity $24\alpha_3 = 8d - a\alpha_1 + \alpha_1^3$ holds integrally in $\overline{\Lambda}_B$; in particular, one cannot divide by $3$ in $\overline{\Lambda}_B \otimes \mathbb{Z}_{(3)}$, whereas $\alpha_3 = (8d - a\alpha_1 + \alpha_1^3)/24$ after inverting $2$ and $3$.
	
	\begin{proposition}[Integral Weierstrass model; cf.~\cite{BuchstaberBunkova2010,BuchstaberBunkova2011,BuchstaberUstinov2015}]\label{prop:integral-weierstrass}
		Over $\overline{\Lambda}_B$, consider the Weierstrass cubic curve
		\begin{equation}\label{eq:weierstrass-int}
			E_W \colon Y^2 + \alpha_1 T Y + d Y = T^3 + 2\beta_2 T^2 + (2\beta_4 + \beta_2^2 + 3\alpha_1\alpha_3) T.
		\end{equation}
		\begin{enumerate}
			\item The substitution $y = 2Y + \alpha_1 T + d$ transforms $E_W$ over $\overline{\Lambda}_B[1/2]$ into the shifted Weierstrass cubic
			\begin{equation}\label{eq:curve}
				E \colon y^2 = 4T^3 + a T^2 + b T + d^2,
			\end{equation}
			and the standard Tate discriminant $\Delta_W \in \overline{\Lambda}_B^{-24}$ of $E_W$ satisfies
			\[
			16\Delta_W = \Delta := a^2 b^2 - 16 b^3 - 4 a^3 d^2 + 72 a b d^2 - 432 d^4.
			\]
			Moreover, modulo $(2, \alpha_1)$ we have $\Delta_W \equiv \alpha_3^4 \pmod{2, \alpha_1}$.
			\item The strict power series $z(x) := x/w(x) \in \overline{\Lambda}_B[[x]]$ corresponds to the standard Tate local parameter $-T/Y$ at the identity section $\mathcal{O}$ of $E_W$, and defines a strict isomorphism of formal group laws
			\[
			z \colon F_B \xrightarrow{\;\sim\;} \widehat{E}_W \qquad \text{over } \overline{\Lambda}_B.
			\]
		\end{enumerate}
	\end{proposition}
	
	\begin{proof}
		(1) Substituting $y = 2Y + \alpha_1 T + d$ into \eqref{eq:curve} and using $a = \alpha_1^2 + 8\beta_2$, $2\alpha_1 d = 6\alpha_1\alpha_3 + 2\alpha_1^2\beta_2$, and $b = 8\beta_4 + 4\beta_2^2 + 2\alpha_1^2\beta_2 + 18\alpha_1\alpha_3$ gives $4$ times \eqref{eq:weierstrass-int}. Comparing the standard Weierstrass invariants $(\mu_1, \mu_2, \mu_3, \mu_4, \mu_6) = (\alpha_1, 2\beta_2, d, 2\beta_4 + \beta_2^2 + 3\alpha_1\alpha_3, 0)$ gives $(b_2, b_4, b_6, b_8) = (a, b/2, d^2, \dots)$ and hence $\Delta_W = \Delta/16 \in \overline{\Lambda}_B^{-24}$. Reducing \eqref{eq:weierstrass-int} modulo $(2, \alpha_1)$ yields $Y^2 + \alpha_3 Y = T^3 + \beta_2^2 T$, whose Tate discriminant is $\Delta_W \equiv \alpha_3^4 \pmod{2, \alpha_1}$.
		
		(2) As pointed out by V.~M.~Buchstaber, this integral strict isomorphism follows directly from the formulas of \cite{BuchstaberBunkova2010,BuchstaberBunkova2011} and \cite{BuchstaberUstinov2015}. Over $R_{\mathbb{Q}} := \overline{\Lambda}_B \otimes \mathbb{Q}$, let $f(t)$ be the exponential of $F_B$ (which coincides with the Krichever exponential \cite{Bakuradze2013,Bakuradze2014}), so that $f'(t) = w(f(t))$. By \cite[Theorem~5.6]{BuchstaberBunkova2011} (see also \cite[Lemma~44]{BuchstaberBunkova2010} and \cite[\S 7, (7.1)]{Bakuradze2014}), the function $\phi(t) := f(t)/f'(t) = z(f(t))$ satisfies the differential equation
		\begin{equation}\label{eq:phi-ode}
			(\phi')^2 = 1 + c_1\phi + c_2\phi^2 + c_3\phi^3 + c_4\phi^4,
		\end{equation}
		which, by \cite[Corollary~3.6 and (3.6)]{BuchstaberBunkova2011}, is the differential equation for the exponential of the elliptic formal group law $\widehat{E}_W$ in the Tate parameter $-T/Y$ with Weierstrass parameters $(\mu_1, \mu_2, \mu_3, \mu_4, 0)$, where
		\[
		c_1 = -2\mu_1, \quad c_2 = \mu_1^2 - 2\mu_2, \quad c_3 = 2\mu_1\mu_2 - 4\mu_3, \quad c_4 = \mu_2^2 - 4\mu_4.
		\]
		Setting $x = f(t)$, we have $\phi(t) = x/w(x)$ and $\phi'(t) = (w(x) - x w'(x))/w(x)$, so \eqref{eq:phi-ode} becomes
		\[
		w^2(w - x w')^2 = w^4 + c_1 x w^3 + c_2 x^2 w^2 + c_3 x^3 w + c_4 x^4.
		\]
		Comparing coefficients of $x, x^2, x^3, x^4$ yields
		\begin{equation}\label{eq:p12}
			c_1 = -2\alpha_1, \qquad c_2 = \alpha_1^2 - 4\beta_2, \qquad c_3 = -6\beta_3, \qquad c_4 = -8\beta_4 - 6\alpha_1\beta_3.
		\end{equation}
		Substituting $\beta_3 = 2\alpha_3$ (which holds by \cite[(6.14)]{BuchstaberUstinov2015}; cf.\ also \cite[Corollary~5.5]{BuchstaberBunkova2011}) gives $\mu_1 = \alpha_1$, $\mu_2 = 2\beta_2$, $\mu_3 = 3\alpha_3 + \alpha_1\beta_2 = d$, $\mu_4 = 2\beta_4 + \beta_2^2 + 3\alpha_1\alpha_3$, and $\mu_6 = 0$, all belonging to $\overline{\Lambda}_B$.
		
		Since $w(0) = 1$, the series $z(x) = x/w(x) = x + O(x^2)$ and its compositional inverse lie in $\overline{\Lambda}_B[[x]]$, and the formal group law $\widehat{E}_W$ in the Tate parameter $-T/Y$ is defined over $\overline{\Lambda}_B$. Over $R_{\mathbb{Q}}$, both $z(f(t)) = \phi(t)$ and the exponential of $\widehat{E}_W$ satisfy \eqref{eq:phi-ode} with initial conditions $\phi(0) = 0$, $\phi'(0) = 1$, hence coincide. Thus $z(F_B(x,y)) = \widehat{E}_W(z(x), z(y))$ holds over $R_{\mathbb{Q}}$. Because both sides belong to $\overline{\Lambda}_B[[x,y]]$ and $\overline{\Lambda}_B$ is torsion-free, the identity holds over $\overline{\Lambda}_B$.
	\end{proof}

	\section{Freeness of $\overline{\Lambda}_B$ over Polynomial Subrings}
	
	We first isolate the leading $\alpha_1$-term of $p\beta_p$ for odd primes $p \ge 3$.
	
	\begin{lemma}[Leading $\alpha_1$-term of $p\beta_p$]\label{lem:p-betap}
		For every odd prime $p = 2n + 1 \ge 3$, under the specialization $a = d = b = 0$ in $\overline{\Lambda}_B \otimes \mathbb{Z}_{(p)}$, one has
		\[
		(p\beta_p)\big|_{a=d=b=0}
		= \frac{(p-1)^{p-1}}{(p-1)!\,2^p}\,\alpha_1^p
		\equiv -\frac{1}{2}\,\alpha_1^p \pmod{p}.
		\]
	\end{lemma}
	
	\begin{proof}
		Consider the epimorphism $\overline{\Lambda}_B \twoheadrightarrow \Lambda_{Ab}$ of \cite[Lemma~2.7]{BuchstaberUstinov2015}, writing the generators of $\Lambda_{Ab} = \mathcal{R}_4$ as $\bar{\alpha}_k$ to avoid conflict with $\overline{\Lambda}_B$. It sends $\beta_k \mapsto \bar{\alpha}_k$ ($k \ge 2$), $\alpha_1 \mapsto \bar{\alpha}_1$, $a \mapsto \bar{\alpha}_1^2 + 8\bar{\alpha}_2 =: 4\bar{\beta}$, and $d, b \mapsto 0$. Further specializing $\bar{\beta} = 0$ (i.e., $\bar{\alpha}_2 = -\bar{\alpha}_1^2/8$, where the exponential reduces to $f(u) = u e^{\alpha_1 u/2}$) in \cite[(3.22)]{BuchstaberUstinov2015} gives
		\begin{align*}
			(p\beta_p)\big|_{a=d=b=0}
			&= p\bar{\alpha}_{2n+1}\big|_{\bar{\beta}=0}
			= -\frac{4\bar{\alpha}_1(-\bar{\alpha}_1^2/8)n^2}{(p-1)!}\left((2n)^2\frac{\bar{\alpha}_1^2}{4}\right)^{n-1} \\
			&= \frac{(p-1)^{p-1}}{(p-1)!\,2^p}\,\bar{\alpha}_1^p
			\equiv -\frac{1}{2}\,\bar{\alpha}_1^p \pmod{p},
		\end{align*}
		by Wilson's theorem $(p-1)! \equiv -1 \pmod{p}$ and Fermat's little theorem $2^p \equiv 2 \pmod{p}$.
	\end{proof}
	
	We now prove our main structural theorem. While the $p = 2$ part follows directly from \cite[Theorem~6.1 and Lemma~6.2]{BuchstaberUstinov2015}, establishing freeness over the three-parameter Weierstrass subring at odd primes $p \ge 3$ requires additional arithmetic arguments---via Lemma~\ref{lem:p-betap} for $p > 3$ and an explicit degree-$9$ reduction for the exceptional prime $p = 3$.
	
	\begin{theorem}[Freeness of $\overline{\Lambda}_B$]\label{thm:freeness}
		\begin{enumerate}
			\item At $p = 2$, the localization $\overline{\Lambda}_B \otimes \mathbb{Z}_{(2)}$ is a free module over the polynomial subring $\mathbb{Z}_{(2)}[\alpha_1, \beta_2, \alpha_3]$ with basis
			\[
			\mathcal{B}_2 := \bigl\{\beta_4^{k_2}\beta_8^{k_3}\beta_{16}^{k_4}\cdots : 0 \le k_r \le 1\bigr\}
			\]
			(where only finitely many exponents are nonzero).
			\item For every odd prime $p \ge 3$, the localization $\overline{\Lambda}_B \otimes \mathbb{Z}_{(p)}$ is a free module over the polynomial subring $\mathbb{Z}_{(p)}[a, d, b]$ with basis
			\[
			\mathcal{B}_p := \bigl\{\alpha_1^{m_1}\beta_p^{k_1}\beta_{p^2}^{k_2}\beta_{p^3}^{k_3}\cdots : 0 \le m_1, k_1, k_2, \dots \le p - 1\bigr\}.
			\]
			\item Globally over $\mathbb{Z}[1/2]$, the ring $\overline{\Lambda}_B[1/2] \cong \Lambda_B[1/2]$ is a free graded $\mathbb{Z}[1/2][a, d, b]$-module with a homogeneous basis $\{e_m : m \ge 0\}$ containing exactly one element $e_m \in \overline{\Lambda}_B^{-2m}[1/2]$ in each cohomological degree $-2m$.
		\end{enumerate}
	\end{theorem}
	
	\begin{proof}
		By Theorem~\ref{thm:BU}(1), for every prime $p \ge 2$ the localization $\overline{\Lambda}_B \otimes \mathbb{Z}_{(p)}$ is torsion-free and multiplicatively generated by $\alpha_1, \beta_2, \alpha_3, \beta_4$ and $\beta_{p^r}$ ($r \ge 1$), with graded dimensions
		\begin{align*}
			\dim_{\mathbb{F}_p}\bigl(\overline{\Lambda}_B^{-2m} \otimes \mathbb{F}_p\bigr)
			&= \operatorname{rank}_{\mathbb{Z}}\bigl(\overline{\Lambda}_B^{-2m}\bigr) \\
			&= \bigl[t^m\bigr]\frac{1}{(1-t)(1-t^2)(1-t^3)(1-t^4)}.
		\end{align*}
		
		\emph{Proof of (1) ($p = 2$).} This follows directly from \cite[Theorem~6.1 and Lemma~6.2]{BuchstaberUstinov2015}. Since $\beta_2$ is already among $\alpha_1, \beta_2, \alpha_3$, the ring $\overline{\Lambda}_B \otimes \mathbb{F}_2$ is generated by $\alpha_1, \beta_2, \alpha_3$ and $\beta_{2^r}$ ($r \ge 2$). Order these generators as $\alpha_1, \beta_2, \alpha_3 < \beta_4 < \beta_8 < \beta_{16} < \cdots$ and order monomials of a fixed cohomological degree $-2m$ lexicographically from the largest generator down. By Theorem~\ref{thm:BU}(2) for $p = 2$, for every $r \ge 2$ the relation \eqref{eq:BU-rel} reduces modulo $2$ to an expression for $\beta_{2^r}^2$ (with unit coefficient $\gamma_2(r) \equiv 1 \pmod{2}$) in terms of monomials of degree $< 2$ in $\beta_{2^r}$ involving only generators strictly smaller than $\beta_{2^r}$. Since each homogeneous degree $-2m$ contains only finitely many monomials, reduction terminates in finitely many steps, so $\overline{\Lambda}_B \otimes \mathbb{F}_2$ is spanned over $\mathbb{F}_2[\alpha_1, \beta_2, \alpha_3]$ by $\mathcal{B}_2$ (cf.~\cite[(6.17)]{BuchstaberUstinov2015}). The generating function of the spanning monomials $\alpha_1^{m_1}\beta_2^{m_2}\alpha_3^{m_3} \cdot e$ ($e \in \mathcal{B}_2$) telescopes to
		\[
		\frac{1}{(1-t)(1-t^2)(1-t^3)} \prod_{r=2}^\infty \frac{1 - t^{2^{r+1}}}{1 - t^{2^r}}
		= \frac{1}{(1-t)(1-t^2)(1-t^3)(1-t^4)},
		\]
		matching $\dim_{\mathbb{F}_2}(\overline{\Lambda}_B^{-2m} \otimes \mathbb{F}_2)$. Hence $\overline{\Lambda}_B \otimes \mathbb{F}_2$ is a free $\mathbb{F}_2[\alpha_1, \beta_2, \alpha_3]$-module with basis $\mathcal{B}_2$.
		
		Consider the graded $\mathbb{Z}_{(2)}[\alpha_1, \beta_2, \alpha_3]$-module homomorphism
		\[
		\Psi_2 \colon \bigoplus_{e \in \mathcal{B}_2} \mathbb{Z}_{(2)}[\alpha_1, \beta_2, \alpha_3] \cdot e \longrightarrow \overline{\Lambda}_B \otimes \mathbb{Z}_{(2)}.
		\]
		In each fixed degree $-2m$, both sides are finitely generated free $\mathbb{Z}_{(2)}$-modules of the same rank, and $\Psi_2 \otimes_{\mathbb{Z}_{(2)}} \mathbb{F}_2$ is an isomorphism. By Nakayama's lemma, $\Psi_2$ is surjective, hence an isomorphism in every degree.
		
		\emph{Proof of (2) ($p \ge 3$).} We first show that $\overline{\Lambda}_B \otimes \mathbb{F}_p$ is a free $\mathbb{F}_p[a, d, b]$-module with basis $\mathcal{B}_p$.
		
		\emph{Case $p = 3$.} By \eqref{eq:alpha-beta}, $\beta_2 \equiv \alpha_1^2 - a \pmod{3}$ and (since $96 d = 12(12\beta_3 + a\alpha_1 - \alpha_1^3) \equiv 0 \pmod{3}$) $\beta_4 \equiv a^2 - a\alpha_1^2 - b \pmod{3}$, so $\mathbb{F}_3[\alpha_1, \beta_2, \beta_4] = \mathbb{F}_3[\alpha_1, a, b]$. Order the generators as $\alpha_1, a, b < \beta_3 < \beta_9 < \beta_{27} < \cdots$ and order monomials of a fixed degree $-2m$ lexicographically from the largest generator down. By Theorem~\ref{thm:BU}(2) for $r \ge 2$, together with the degree-$9$ congruence
		\[
		\beta_3^3 \equiv b^2 \alpha_1 - a b \alpha_1^3 + a^2 \alpha_1^5 + a^3 \beta_3 - a^4 \alpha_1 \pmod{3\overline{\Lambda}_B[1/2]}
		\]
		for $r = 1$---which is obtained from \eqref{eq:phi-ode}--\eqref{eq:p12} and $w(x) = B(x) + \alpha_1 x$ by successively comparing coefficients up to degree $9$: the resulting expressions for $\beta_5, \dots, \beta_8$ have denominators not divisible by $3$, after which one computes $3\beta_9$ and reduces modulo $3$---each relation expresses $\beta_{3^r}^3$ with unit coefficient in terms of strictly smaller monomials. Reduction therefore terminates in finitely many steps, showing that $\overline{\Lambda}_B \otimes \mathbb{F}_3$ is spanned over $\mathbb{F}_3[\alpha_1, a, b]$ by $\{\beta_3^{k_1}\beta_9^{k_2}\cdots : 0 \le k_r \le 2\}$. The generating function of the spanning monomials is
		\[
		\frac{1}{(1-t)(1-t^2)(1-t^4)} \prod_{r=1}^\infty \frac{1 - t^{3^{r+1}}}{1 - t^{3^r}}
		= \frac{1}{(1-t)(1-t^2)(1-t^3)(1-t^4)},
		\]
		matching $\dim_{\mathbb{F}_3}(\overline{\Lambda}_B^{-2m} \otimes \mathbb{F}_3)$. Thus $\overline{\Lambda}_B \otimes \mathbb{F}_3$ is a free $\mathbb{F}_3[\alpha_1, a, b]$-module with basis $\{\beta_3^{k_1}\beta_9^{k_2}\cdots : 0 \le k_r \le 2\}$. Moreover, by the integral identity $24\alpha_3 = 8d - a\alpha_1 + \alpha_1^3$ in \eqref{eq:alpha-beta}, we have $d \equiv \alpha_1^3 - a\alpha_1 \pmod{3}$, so $\mathbb{F}_3[\alpha_1, a, b]$ is a free $\mathbb{F}_3[a, d, b]$-module of rank $3$ with basis $\{1, \alpha_1, \alpha_1^2\}$. Combining the two gives the $\mathbb{F}_3[a, d, b]$-basis $\mathcal{B}_3$ of $\overline{\Lambda}_B \otimes \mathbb{F}_3$.
		
		\emph{Case $p > 3$.} By \eqref{eq:alpha-beta}, $\mathbb{Z}_{(p)}[\alpha_1, \beta_2, \alpha_3, \beta_4] = \mathbb{Z}_{(p)}[\alpha_1, a, d, b]$. By \cite[(6.19)]{BuchstaberUstinov2015}, $p\beta_p = P_p(\alpha_1, a, d, b) \in \mathbb{Z}_{(p)}[\alpha_1, a, d, b]$ is homogeneous of weighted degree $p$. Since the weights of $\alpha_1, a, d, b$ are $1, 2, 3, 4$, the only monomial of weighted degree $p$ having degree $p$ in $\alpha_1$ is $\alpha_1^p$; thus $P_p(\alpha_1, a, d, b) = c_0 \alpha_1^p + Q(\alpha_1, a, d, b)$ with $\deg_{\alpha_1}(Q) < p$ and $Q(\alpha_1, 0, 0, 0) = 0$. Lemma~\ref{lem:p-betap} gives $c_0 \equiv -\frac{1}{2} \pmod{p}$, and hence
		\[
		P_p(\alpha_1, a, d, b) \equiv -\frac{1}{2}\,\alpha_1^p + Q(\alpha_1, a, d, b) \pmod{p}.
		\]
		Order the generators as $a, d, b < \alpha_1 < \beta_p < \beta_{p^2} < \beta_{p^3} < \cdots$ and order monomials of a fixed weighted degree $m$ lexicographically from the largest generator down. Modulo $p$, the relation $P_p \equiv 0$ expresses $\alpha_1^p$ purely in terms of strictly smaller monomials in $\mathbb{F}_p[\alpha_1, a, d, b]$, while for each $r \ge 1$ the relation \eqref{eq:BU-rel} of Theorem~\ref{thm:BU}(2) expresses $\beta_{p^r}^p$ with unit coefficient in terms of strictly smaller monomials. Reduction terminates in finitely many steps, so $\overline{\Lambda}_B \otimes \mathbb{F}_p$ is spanned over $\mathbb{F}_p[a, d, b]$ by $\mathcal{B}_p$. The generating function of the spanning monomials telescopes to
		\begin{align*}
			\frac{1}{(1-t^2)(1-t^3)(1-t^4)} &\cdot \frac{1 - t^p}{1 - t} \prod_{r=1}^\infty \frac{1 - t^{p^{r+1}}}{1 - t^{p^r}} \\
			&= \frac{1}{(1-t)(1-t^2)(1-t^3)(1-t^4)},
		\end{align*}
		matching $\dim_{\mathbb{F}_p}(\overline{\Lambda}_B^{-2m} \otimes \mathbb{F}_p)$. Thus $\overline{\Lambda}_B \otimes \mathbb{F}_p$ is a free $\mathbb{F}_p[a, d, b]$-module with basis $\mathcal{B}_p$. Lifting from $\mathbb{F}_p$ to $\mathbb{Z}_{(p)}$ by Nakayama's lemma in each homogeneous degree $-2m$, exactly as in the proof of (1), establishes (2).
		
		\emph{Proof of (3).} Let $Q := \overline{\Lambda}_B[1/2] / (a, d, b)$. For every odd prime $p \ge 3$, part (2) implies that $Q \otimes_{\mathbb{Z}[1/2]} \mathbb{Z}_{(p)}$ is a free graded $\mathbb{Z}_{(p)}$-module with basis the image of $\mathcal{B}_p$, whose Hilbert--Poincar\'e series is
		\[
		\frac{1 - t^p}{1 - t} \prod_{r=1}^\infty \frac{1 - t^{p^{r+1}}}{1 - t^{p^r}} = \frac{1}{1 - t} = \sum_{m \ge 0} t^m.
		\]
		Thus each homogeneous piece $Q^{-2m}$ ($m \ge 0$) is a finitely generated $\mathbb{Z}[1/2]$-module whose localization at every maximal ideal of the principal ideal domain $\mathbb{Z}[1/2]$ is free of rank $1$; hence $Q^{-2m} \cong \mathbb{Z}[1/2]$. Choosing a homogeneous lift $e_m \in \overline{\Lambda}_B^{-2m}[1/2]$ of a $\mathbb{Z}[1/2]$-generator of $Q^{-2m}$ for each $m \ge 0$ defines a graded $\mathbb{Z}[1/2][a, d, b]$-module homomorphism
		\[
		\Phi \colon \bigoplus_{m \ge 0} \mathbb{Z}[1/2][a, d, b] \cdot e_m \longrightarrow \overline{\Lambda}_B[1/2].
		\]
		By construction, $\Phi$ is surjective modulo the positively graded ideal $(a, d, b)$, so by the graded Nakayama lemma $\Phi$ is surjective. Since in each degree $-2m$ both sides are finitely generated free $\mathbb{Z}[1/2]$-modules of the same rank $[t^m]\frac{1}{(1-t)(1-t^2)(1-t^3)(1-t^4)}$, $\Phi$ is an isomorphism.
	\end{proof}

	\section{Further Structural Consequences}
	
	In this section we record two algebraic consequences of Theorem~\ref{thm:freeness}, suggested by V.~M.~Buchstaber, together with a brief comparison with the topological approach to global freeness.
	
	\begin{corollary}[Lambert formal group specialization]\label{cor:lambert}
		Under the specialization $a = d = b = 0$, the quotient ring $\Lambda_B[1/2]/(a, d, b)$ is isomorphic as a graded ring to the divided power algebra
		\[
		\Lambda_B[1/2]/(a, d, b) \;\cong\; \Gamma_{\mathbb{Z}[1/2]}(\alpha_1)
		= \bigoplus_{m \ge 0} \mathbb{Z}[1/2]\,\frac{\alpha_1^m}{m!},
		\]
		which is the coefficient ring (after inverting $2$) of the Lambert formal group law with exponential $f_L(t) = t e^{\alpha_1 t/2}$ (cf.~\cite[Remark~3.9]{BuchstaberUstinov2015}).
	\end{corollary}
	
	\begin{proof}
		By the specialization formulas of \cite{BuchstaberUstinov2015} (cf.~the proof of Lemma~\ref{lem:p-betap}), setting $a = d = b = 0$ maps $\beta_n$ ($n \ge 2$) to
		\[
		\bar{\beta}_n = (-1)^{n-1}(n-1)^{n-1}\frac{\alpha_1^n}{2^n n!}.
		\]
		For any odd prime $p$ and any $m \ge 0$ with $p$-adic expansion $m = k_0 + \sum_{r \ge 1} k_r p^r$ ($0 \le k_i \le p-1$), the factors $(p^r - 1)^{p^r - 1}/2^{p^r}$ are units in $\mathbb{Z}_{(p)}$, and by Legendre's formula for $v_p(m!)$ the image of the basis monomial $\alpha_1^{k_0} \prod_{r \ge 1} \beta_{p^r}^{k_r}$ differs from $\alpha_1^m/m!$ by a unit in $\mathbb{Z}_{(p)}$. Hence the specialization induces a graded epimorphism $\Lambda_B[1/2]/(a, d, b) \twoheadrightarrow \Gamma_{\mathbb{Z}[1/2]}(\alpha_1)$. By Theorem~\ref{thm:freeness}(3), both sides are free $\mathbb{Z}[1/2]$-modules of rank $1$ in every degree $-2m$, so this epimorphism is an isomorphism.
	\end{proof}
	
	\begin{corollary}[Freeness over the two-valued formal group ring]\label{cor:two-valued}
		The two-valued formal group law of the square of the modulus associated with $F_B$ \cite{Buchstaber1990,Kornev2026} is defined integrally over $\mathbb{Z}[a_1, a_2, a_3]$, where $(a_1, a_2, a_3) = (-a/4, b/4, -d^2/4)$, and after inverting $2$ its coefficient ring coincides with $S_2 := \mathbb{Z}[1/2][a, b, d^2]$. Moreover, $\Lambda_B[1/2]$ is a free graded $S_2$-module:
		\[
		\Lambda_B[1/2] = \bigoplus_{m \ge 0} \bigl(S_2 e_m \oplus S_2 d e_m\bigr).
		\]
	\end{corollary}
	
	\begin{proof}
		In the normalization of the polynomial law \cite{Buchstaber1990,Kornev2026}, the two-valued formal group is given by
		\[
		(x + y + z - a_2 x y z)^2 = 4(1 + a_3 x y z)(x y + y z + x z + a_1 x y z),
		\]
		with $(a_1, a_2, a_3) = (-a/4, b/4, -d^2/4)$. Rewriting this equation in the monic form $z^2 - \Theta_1(x, y) z + \Theta_2(x, y) = 0$ requires dividing only by a power series with constant term $1$, so both $\Theta_1(x, y)$ and $\Theta_2(x, y)$ have coefficients in $\mathbb{Z}[a_1, a_2, a_3]$. Conversely, the coefficient of $xy$ in $\Theta_1(x, y)$ is $4a_1$, and the coefficients of $x^3 y$ and $x^4 y$ in $\Theta_2(x, y)$ are $2a_2$ and $4a_3$, respectively. Thus, while the law itself is integral over $\mathbb{Z}[a_1, a_2, a_3]$, after inverting $2$ its coefficient ring coincides with $\mathbb{Z}[1/2][a_1, a_2, a_3] = \mathbb{Z}[1/2][a, b, d^2] = S_2$. The free decomposition of $\Lambda_B[1/2]$ over $S_2$ then follows immediately from Theorem~\ref{thm:freeness}(3) and $\mathbb{Z}[1/2][a, d, b] = S_2 \oplus d S_2$.
	\end{proof}
	
	\begin{remark}[Topological approach to global freeness]
		\label{rem:topological-freeness}\,\,
		As observed by V.~M.~Buchstaber, the global freeness statement of Theorem~\ref{thm:freeness}(3) can also be deduced topologically. From the equivalence of $MSU$-module spectra $MU \simeq MSU \wedge \Sigma^{-2}\mathbb{C}P^\infty$ \cite[Proposition~1.2]{PanovChernykh2023}---where $\mathbb{C}P^\infty$ denotes the reduced suspension spectrum, so that the bottom cell of $\Sigma^{-2}\mathbb{C}P^\infty$ lies in dimension $0$---the cellular filtration splits after inverting $2$ (since $MSU_*[1/2]$ is concentrated in even degrees), yielding an equivalence
		\[
		MU[1/2] \;\simeq\; \bigvee_{m \ge 0} \Sigma^{2m} MSU[1/2]
		\]
		in the category of $MSU[1/2]$-modules. Together with \cite[Theorem~6.1]{Totaro2000} and \cite[Proposition~5.1]{Bakuradze2024HHA}, this implies global freeness of $\Lambda_B[1/2]$ over the image of $MSU_*[1/2]$, which in the H\"ohn--Totaro normalization coincides with $\mathbb{Z}[1/2][a, d, b]$. By contrast, the constructive arithmetic proof of Theorem~\ref{thm:freeness} produces explicit local monomial bases $\mathcal{B}_p$ in terms of the coefficients of $F_B$ at every prime $p \ge 2$, including $p = 2$ and $p = 3$.
	\end{remark}

	\section{Integral Landweber Exactness and Additive Splitting}
	
	We recall Landweber's exactness theorem in the form used below.
	
	\begin{theorem}[Landweber's exactness criterion {\cite{Landweber1976}}]\label{thm:landweber-criterion}
		Let $F_R$ be a graded formal group law over a graded ring $R$, classified by $\varphi \colon MU^* \to R$. For each prime $p$, let $u_{p,0} := p$ and let $u_{p,n}$ ($n \ge 1$) be the coefficient of $x^{p^n}$ in the $p$-series $[p]_{F_R}(x)$. If for every prime $p$ and every $n \ge 0$ multiplication by $u_{p,n}$ is injective on $R/(p, u_{p,1}, \dots, u_{p,n-1})$ (allowing the quotient to vanish), then $F_R$ is \emph{Landweber exact}: the functor $MU^*(-) \otimes_{MU^*} R$ is a multiplicative complex oriented cohomology theory on finite CW complexes.
	\end{theorem}
	
	\begin{theorem}[Integral Landweber exactness of $F_B$]\label{thm:landweber}
		The universal Buchstaber formal group law $F_B$ is Landweber exact integrally over the ring $\overline{\Lambda}_B[\Delta_W^{-1}]$. Consequently, the functor
		\[
		E_B^*(-) := MU^*(-) \otimes_{MU^*} \overline{\Lambda}_B[\Delta_W^{-1}]
		\]
		is a multiplicative complex oriented cohomology theory on finite CW complexes (without inverting $2$).
	\end{theorem}
	
	\begin{proof}
		Put $R := \overline{\Lambda}_B[\Delta_W^{-1}]$. We verify the conditions of Theorem~\ref{thm:landweber-criterion} at odd primes $p \ge 3$ and at $p = 2$ separately.
		
		\emph{Odd primes $p \ge 3$.} Set $A := \mathbb{Z}[1/2][a, d, b, \Delta^{-1}]$. Since $c = d^2$, $A$ is a free module of rank $2$ over the Weierstrass ring $A_0 := \mathbb{Z}[1/2][a, b, c, \Delta^{-1}]$. By the classical Landweber exactness of the universal Weierstrass family of smooth elliptic curves over $A_0$ (cf.~\cite{LandweberRavenelStong1995,Franke1992}), the formal group law $\widehat{E}$ of the curve $E \colon y^2 = 4T^3 + aT^2 + bT + d^2$ (with local parameter $Z = \frac{2T}{d - y}$) is Landweber exact over $A$. By Theorem~\ref{thm:freeness}(3), $R[1/2] = \overline{\Lambda}_B[1/2, \Delta^{-1}]$ is a free (hence flat) $A$-module. Moreover, by Proposition~\ref{prop:integral-weierstrass}, the change of parameter
		\[
		Z = \frac{2T}{d - y} = \frac{z}{1 - \alpha_1 z/2}, \qquad
		Z(x) = \frac{x}{w(x) - \alpha_1 x/2} \in \overline{\Lambda}_B[1/2][[x]],
		\]
		defines a strict isomorphism $F_B \xrightarrow{\sim} \widehat{E} \otimes_A R[1/2]$ over $R[1/2]$. Since Landweber's regularity conditions are preserved by flat base change and by strict isomorphism, $F_B$ satisfies the criterion of Theorem~\ref{thm:landweber-criterion} at every odd prime $p \ge 3$.
		
		\emph{The prime $p = 2$.} We use a direct simplification pointed out by V.~M.~Buchstaber. Differentiating the defining identity $F_B(x,y)(x B(y) - y B(x)) = x^2 A(y) - y^2 A(x)$ with respect to $y$ and setting $y = x$ yields the duplication formula
		\begin{equation}\label{eq:duplication}
			[2]_{F_B}(x) = \frac{2x A(x) - x^2 A'(x)}{B(x) - x B'(x)},
		\end{equation}
		whose denominator has constant term $1$. Since $A(x) = 1 + \alpha_1 x + \alpha_3 x^3 + O(x^4)$, expanding \eqref{eq:duplication} gives
		\[
		u_{2,1} \equiv \alpha_1 \pmod{2}, \qquad
		[2]_{F_B}(x) \equiv \alpha_3 x^4 + O(x^5) \pmod{2, \alpha_1},
		\]
		and hence $u_{2,2} \equiv \alpha_3 \pmod{2, \alpha_1}$.
		
		Since $\overline{\Lambda}_B$ is torsion-free (Theorem~\ref{thm:BU}(1)), multiplication by $2$ is injective on $R = \overline{\Lambda}_B[\Delta_W^{-1}]$. By Theorem~\ref{thm:freeness}(1), $\overline{\Lambda}_B \otimes \mathbb{F}_2$ is a free module over the polynomial ring $\mathbb{F}_2[\alpha_1, \beta_2, \alpha_3]$, so $(2, \alpha_1, \alpha_3)$ is a regular sequence in $\overline{\Lambda}_B$. In particular, multiplication by $u_{2,1} = \alpha_1$ is injective on $R/2R$ by flatness of localization. Moreover, by Proposition~\ref{prop:integral-weierstrass}(1) we have $\Delta_W \equiv \alpha_3^4 \pmod{2, \alpha_1}$, so $u_{2,2} \equiv \alpha_3$ becomes a unit in the quotient $R/(2, \alpha_1) = (\overline{\Lambda}_B/(2, \alpha_1))[\Delta_W^{-1}]$. Consequently, $R/(2, u_{2,1}, u_{2,2}) = 0$, and all higher conditions of Theorem~\ref{thm:landweber-criterion} hold vacuously at $p = 2$.
	\end{proof}
	
	We now compare $E_B^*(-)$ after inverting $2$ with the Baas--Sullivan theory $MU^*_\Sigma(-)[1/2]$ and record the resulting additive splitting. Recall from \cite{Bakuradze2022,Bakuradze2024} that there is a regular sequence $\Sigma = (y_i : i \ge 5)$ in $MU^*[1/2]$ ($y_i \in MU^{-2i}[1/2]$) such that $MU^*[1/2]/\Sigma \cong \Lambda_B[1/2]$, and the associated Baas--Sullivan cobordism theory $MU^*_\Sigma(-)[1/2]$ \cite{Baas1973} admits a commutative, associative, complex oriented multiplicative structure whose formal group law is $F_B$. Let $\mathrm{Ell}_A^*(-) := MU^*(-) \otimes_{MU^*} A$ be the Landweber exact elliptic cohomology theory over $A = \mathbb{Z}[1/2][a, d, b, \Delta^{-1}]$.
	
	\begin{corollary}[Topological realization and additive splitting]\label{cor:splitting}
		After inverting $2$, the canonical complex orientation induces a natural isomorphism of multiplicative cohomology theories on finite CW complexes
		\[
		E_B^*(-)[1/2] = MU^*(-) \otimes_{MU^*} \Lambda_B[1/2, \Delta^{-1}]
		\;\xrightarrow{\;\sim\;}\; MU^*_\Sigma(-)[1/2, \Delta^{-1}].
		\]
		In particular, the localized theory $MU^*_\Sigma(-)[1/2, \Delta^{-1}]$ is independent of the choice of regular sequence $\Sigma$ realizing $\Lambda_B[1/2]$. Moreover, the global basis $\{e_m : m \ge 0\}$ of Theorem~\ref{thm:freeness}(3) induces an additive natural isomorphism for every finite CW complex $X$,
		\[
		MU^*_\Sigma(X)[1/2, \Delta^{-1}]
		\;\cong\; \bigoplus_{m \ge 0} \mathrm{Ell}_A^{*+2m}(X).
		\]
	\end{corollary}
	
	\begin{proof}
		Since $MU^*_\Sigma(-)[1/2, \Delta^{-1}]$ (formed as the filtered colimit of multiplication by $\Delta$) is a multiplicative complex oriented cohomology theory with coefficient ring $\Lambda_B[1/2, \Delta^{-1}]$ and formal group law $F_B$, the complex orientation induces a natural transformation of multiplicative cohomology theories $E_B^*(-)[1/2] \to MU^*_\Sigma(-)[1/2, \Delta^{-1}]$ which is an isomorphism on a point, hence on all finite CW complexes.
		
		For the additive splitting, for the curve $E \colon y^2 = 4T^3 + aT^2 + bT + d^2$ over the three-parameter ring $A = \mathbb{Z}[1/2][a, d, b, \Delta^{-1}]$ we use the local parameter
		\[
		Z = \frac{2T}{d - y} = \frac{z}{1 - \alpha_1 z/2}, \qquad
		Z(x) = \frac{x}{w(x) - \alpha_1 x/2}.
		\]
		Changing the complex orientation of $E_B^*(-)[1/2]$ via the strict isomorphism $Z \colon F_B \xrightarrow{\sim} \widehat{E}$ identifies the formal group law with the base change of $\widehat{E}$ from $A$ to $\Lambda_B[1/2, \Delta^{-1}]$. The additive natural isomorphism then follows immediately from Theorem~\ref{thm:freeness}(3), which gives $\Lambda_B[1/2, \Delta^{-1}] \cong \bigoplus_{m \ge 0} A \cdot e_m$ as a graded $A$-module.
	\end{proof}
	
	\begin{remark}[Necessity of localization]\label{rem:necessity-loc}
		Without localization, $F_B$ is \emph{not} Landweber exact over $\overline{\Lambda}_B$ at any prime $p \ge 2$, nor over $\Lambda_B[1/2]$ at any odd prime $p \ge 3$. Indeed, each $u_{p,j}$ ($j \ge 1$) is homogeneous of strictly negative cohomological degree $-2(p^j - 1)$. If $(p, u_{p,1}, \dots, u_{p,5})$ were a regular sequence in $\overline{\Lambda}_B$, then the graded $\mathbb{F}_p$-module $M_5 := \overline{\Lambda}_B/(p, u_{p,1}, \dots, u_{p,5})$ would have Hilbert--Poincar\'e series
		\begin{align*}
			P_5(t) &:= \sum_{m \ge 0} \dim_{\mathbb{F}_p}\bigl(M_5^{-2m}\bigr)\,t^m \\
			&\phantom{:}= \frac{\prod_{j=1}^{5}(1 - t^{p^j - 1})}{(1-t)(1-t^2)(1-t^3)(1-t^4)}
		\end{align*}
		with non-negative integer coefficients and constant term $P_5(0) = 1$, forcing $P_5(t) \ge 1$ for all $t \in [0, 1)$. Yet the numerator has a zero of order $5$ at $t = 1$ while the denominator has a zero of order $4$, giving $\lim_{t \to 1^-} P_5(t) = 0$, a contradiction. (The same pole-order argument applies to any connective ring whose mod-$p$ Hilbert--Poincar\'e series has a finite-order pole at $t = 1$, including the unlocalized Abel ring $\Lambda_{Ab}$.)
	\end{remark}

	\section{Comparison with Related Theories and Concluding Remarks}
	
	We conclude by placing Theorems~\ref{thm:freeness} and~\ref{thm:landweber} alongside related constructions in the literature.
	
	\begin{enumerate}
		\item \emph{Krichever formal group law and Levine--Yang--Zhao \cite{LYZ}.} Over $\mathbb{Q}$, $F_B$ coincides with the four-parameter Krichever--H\"ohn elliptic formal group law \cite{Krichever1990,Hohn2004,BuchstaberBunkova2011} (see also \cite{Bakuradze2013,Bakuradze2014}), whose restriction to $SU$-cobordism kills the ideal of $SU$-flops \cite{Totaro2000}; the geometric interpretation of the two-variable elliptic genus via Jacobi orientations is developed in \cite{AFG2008}.
		
		In \cite[\S 3]{LYZ}, the authors use \cite[Lemma~44]{BuchstaberBunkova2010} to construct a Weierstrass model over a finitely generated polynomial ring and establish Landweber exactness of the Krichever formal group law in \cite[Theorem~3.2]{LYZ} after inverting $2$ and the discriminant. By contrast, the present paper investigates the universal, infinitely generated coefficient ring $\Lambda_B[1/2]$ (and its torsion-free integral form $\overline{\Lambda}_B$ at $p = 2$). As shown in the proof of Theorem~\ref{thm:landweber}, after inverting $2$ our Landweber exactness over $\Lambda_B[1/2, \Delta^{-1}]$ follows by flat base change from the smaller ring $A = \mathbb{Z}[1/2][a, d, b, \Delta^{-1}]$. Notably, the canonical inclusion of the four-parameter polynomial ring $R_0 := A[\alpha_1] \hookrightarrow \Lambda_B[1/2, \Delta^{-1}]$ is \emph{not} flat at any odd prime $p \ge 3$: $R_0/(p)$ is an integral domain and $\Lambda_B[1/2, \Delta^{-1}]/(p) \neq 0$, yet the nonzero elements $f = 8d - a\alpha_1 + \alpha_1^3 \in R_0/(3)$ (for $p = 3$) and $P_p(\alpha_1, a, d, b) \in R_0/(p)$ (for $p > 3$) act as zero on $\Lambda_B[1/2, \Delta^{-1}]/(p)$. Thus Landweber exactness cannot be deduced by applying flat base change along the four-parameter inclusion $R_0 \hookrightarrow \Lambda_B[1/2, \Delta^{-1}]$; it is precisely freeness over the three-parameter ring $A$ that yields the required flat extension. Furthermore, the integral Weierstrass model \eqref{eq:weierstrass-int} over $\overline{\Lambda}_B[\Delta_W^{-1}]$ treats all primes $p \ge 2$ uniformly, without inverting $2$ or $3$.
		
			\item \emph{Kornev \cite{Kornev2026,Kornev2026ext}.} A recent construction in \cite{Kornev2026} studies a three-parameter formal group law $F_{Bc}$ (with odd exponential, whose modulus square yields Buchstaber's two-valued formal group) over the polynomial ring $R_{Bc} = \mathbb{Z}[1/2, a_1, a_2, a_3]$ ($\deg a_i = -4i$). Its intersection with $F_B$ is the Ochanine genus ($a_3 = 0$) \cite[Theorem~3.1(v)]{Kornev2026}, and in the extended version \cite[Theorem~4.2]{Kornev2026ext} it is shown that $F_{Bc}$ is Landweber exact over the discriminant localization $R_{Bc}[\Delta_{Bc}^{-1}]$ (yielding a natural isomorphism $\mathrm{U}^*(-) \otimes_{\Omega_{\mathrm{U}}} R_{Bc}[\Delta_{Bc}^{-1}] \xrightarrow{\sim} \mathrm{Buc}^*(-)[\Delta_{Bc}^{-1}]$). As noted by V.~M.~Buchstaber, over $\Lambda_B[1/2]$ the strict coordinate change
		\[
		v = x\sqrt{-\bar{x}/x},
		\]
		where $\bar{x}$ denotes the formal inverse of $x$ in $F_B$, transforms $F_B$ into a formal group law with odd exponential $f_{Bc}$ over $\Lambda_B[1/2]$. In the parameters $(a_1, a_2, a_3) = (-a/4, b/4, -d^2/4)$ of Corollary~\ref{cor:two-valued}, this formal group law is the base change of Kornev's formal group law $F_{Bc}$, and the discriminants of the corresponding cubics differ by a unit in $\mathbb{Z}[1/2]$ (in the normalization $\Delta_{Bc} = \operatorname{disc}_t(t^3 - a_1 t^2 + a_2 t - a_3)$, the factor relating it to $\Delta$ is $2^8$). Since Corollary~\ref{cor:two-valued} implies that $\Lambda_B[1/2, \Delta^{-1}]$ is a free (hence flat) $S_2[\Delta^{-1}]$-module, Landweber exactness of $F_B$ over $\Lambda_B[1/2, \Delta^{-1}]$ at odd primes $p \ge 3$ can also be obtained as an alternative proof from \cite[Theorem~4.2]{Kornev2026ext} via flat base change and strict isomorphism. By contrast, our direct proof of Theorem~\ref{thm:landweber} retains all four rational parameters $(\alpha_1, a, d, b)$ and works integrally over the infinitely generated ring $\overline{\Lambda}_B[\Delta_W^{-1}]$ at all primes, including $p = 2$.

		\item \emph{Elliptic cohomology.} Passing to the torsion-free quotient of 
		\[
		\Lambda_B[1/2, \Delta^{-1}]/(\alpha_1, \alpha_3),
		\]
		where $\alpha_1, \alpha_3$ are the odd-degree coefficients of $A(x)$ from Section~1, so that $d = 3\alpha_3 + \alpha_1\beta_2 = 0$ and $w(x)^2 = 1 + \frac{a}{4}x^2 + \frac{b}{4}x^4$; equivalently, applying the specialization
		\[
		\Lambda_B[1/2, \Delta^{-1}] \longrightarrow \mathbb{Z}[1/2][\delta, \varepsilon, \Delta_{\mathrm{Ell}}^{-1}],
		\qquad \delta = -\frac{a}{8},\quad \varepsilon = \frac{b}{4},
		\]
		sending $\alpha_1, \alpha_3 \mapsto 0$, recovers the Euler--Ochanine elliptic formal group law over $\mathbb{Z}[1/2][\delta, \varepsilon, \Delta_{\mathrm{Ell}}^{-1}]$, which is Landweber exact of height at most $2$ \cite{Ochanine1987,LandweberRavenelStong1995}.
		
		\item \emph{Abel cohomology and $KO^*[1/2]$.} Under the nodal degeneration $d = b = 0$, $a = \alpha_1^2 + 8\beta_2 = 4\beta$ of \eqref{eq:curve} ($y^2 = T^2(4T + a)$), the universal Abel ring $\Lambda_{Ab}$ ($\mathcal{R}_4$ in \cite{BuchstaberUstinov2015}) is torsion-free integrally \cite[Theorem~5.1]{BuchstaberUstinov2015}, with $u_{2,1} = \alpha_1$ and $a \equiv \alpha_1^2 \pmod{2}$. Inverting the single integral element $a \in \Lambda_{Ab}^{-4}$ yields the height-$1$ Landweber exact Abel cohomology theory over $\Lambda_{Ab}[a^{-1}]$ \cite{BuchstaberKholodov1990}, realized topologically as $MU^*_{\Sigma_3}(-)[a^{-1}]$ \cite{Busato2002} (where after inverting $2$, the ideal $I_{Ab}[1/2]$ is generated by the regular sequence $\Sigma_3 = (x_3, x_4, x_5, \dots)$ of $MSU^*[1/2]$-generators as in \cite[Proposition~7.1]{Bakuradze2024HHA}). Further specializing $\alpha_1 \mapsto 0$ (passing to the torsion-free quotient $\mathbb{Z}[1/2][\beta^{\pm 1}]$ of $\Lambda_{Ab}[1/2, a^{-1}]/(\alpha_1)$, realized topologically via \cite{Bakuradze2024}) recovers $KO^*(-)[1/2]$, corresponding to the $\hat{A}$-genus formal group law.
		
		\item \emph{$c_1$-spherical cobordism $W^*$.} In the opposite direction, rather than killing a tail of $SU$-generators, Panov and Chernykh \cite{PanovChernykh2023} studied $c_1$-spherical bordism $W^*$ equipped with $SU$-bilinear multiplications $*_q$ ($q \in \mathbb{Z}$), and Chernykh \cite{Chernykh2023} proved that the associated formal group law $F_W$ is Landweber exact integrally (with no localization required).
	\end{enumerate}
	
	\section*{Acknowledgments}
	The author is deeply grateful to V.~M.~Buchstaber for his attentive reading of earlier versions of this paper, his encouraging interest, and numerous valuable remarks and suggestions. In particular, the derivation of the integral Weierstrass model in Proposition~\ref{prop:integral-weierstrass} from \cite{BuchstaberBunkova2010,BuchstaberBunkova2011,BuchstaberUstinov2015}, the direct duplication-formula simplification at $p = 2$ in Theorem~\ref{thm:landweber}, the structural consequences in Corollaries~\ref{cor:lambert} and~\ref{cor:two-valued}, the comparison with \cite{Kornev2026ext} via the strict coordinate change $v = x\sqrt{-\bar{x}/x}$, and the topological perspective in Remark~\ref{rem:topological-freeness} were incorporated following his comments.

\end{document}